\documentclass[11pt,reqno]{amsart}
\usepackage[letterpaper,hmargin=1.12in,top=1.06in,bottom=1.04in]{geometry}
\usepackage{amsmath}
\usepackage{amssymb,microtype}
\usepackage[hidelinks,bookmarksnumbered]{hyperref}
\usepackage{enumitem}

\hypersetup{pdftitle={Sharp radial projection estimates in higher dimensions},pdfauthor={Yudong Liang},pdfsubject={Geometric measure theory},pdfkeywords={radial projection, Hausdorff dimension, Exceptional sets}}
\numberwithin{equation}{section}
\newtheorem{theorem}{Theorem}[section]
\newtheorem{prop}[theorem]{Proposition}

\newtheorem{corollary}[theorem]{Corollary}
\theoremstyle{definition}
\newtheorem{defn}[theorem]{Definition}
\theoremstyle{remark}
\newtheorem{remark}[theorem]{Remark}
\newcommand{\R}{\mathbb R}
\newcommand{\dimH}{\dim_{\mathrm H}}
\newcommand{\HH}{\mathcal H}
\DeclareMathOperator{\supp}{spt}
\DeclareMathOperator{\dist}{dist}
\title{Sharp radial projection estimates in higher dimensions}
\author{Yudong Liang}
\address{School of Mathematical Sciences,
Beijing Normal University, Beijing, China}
\email{yudongliang@mail.bnu.edu.cn}
\date{}
\begin{document}
\begin{abstract}
Let $X,Y\subset\R^d$ be nonempty Borel sets of Hausdorff dimensions $s,t$, respectively, and let $1\le k\le d-1$ be an integer. If $X$ is not contained in any affine $k$-plane and $s>k-1$, we prove that
\[
\sup_{x\in X}\dimH\pi_x(Y\setminus\{x\})\geq\min\{t,\frac{s+t}{2},k\}.
\]
We also establish a corresponding estimate when $X$ is contained in an affine $k$-plane. Together, these estimates are equivalent to a trichotomy for the exceptional sets of radial projections. Moreover, we construct sharp examples for the first estimate.
\end{abstract}
\maketitle
\setcounter{tocdepth}{1}
\tableofcontents

\section{Introduction}\label{sec:intro}

For $x\in\R^d$, consider the radial projection at $x$:
\[
  \pi_x: \R^d\setminus\{x\}\to S^{d-1},
  \qquad \pi_x(y)=\frac{y-x}{|y-x|}.
\]
How large can the Hausdorff dimension of $\pi_x(Y\setminus\{x\})$ be? More precisely, we study the quantity
\[
  \sup_{x\in X}\dimH\pi_x(Y\setminus\{x\}).
\]
Our main result generalizes a recent theorem of Cs\"ornyei and Stull \cite[Theorem 1.3]{CS}. For more background on radial projections, see Section 1.2.

\begin{theorem}\label{thm:sets}
Let $d\geq2$, $1\leq k\leq d-1$, and let $X,Y\subset\R^d$ be nonempty Borel sets. Assume that $X$ is not contained in any $k$-plane and $\dimH X>k-1$. Then
\begin{equation}\label{eq:set}
   \sup_{x\in X}\dimH\pi_x(Y\setminus\{x\})\ge\min\{\dimH Y,\frac{\dimH X+\dimH Y}{2},k\}.
\end{equation}
Moreover, this lower bound is sharp.
\end{theorem}

The assumption that $X$ is not contained in any affine $k$-plane is essential in general. Indeed, let $H$ be an affine $k$-plane and let $X_1,Y\subset H$ be two Borel sets with $\dimH X_1=\dimH Y>k-1$. Then $\dimH\pi_x(Y\setminus\{x\})\leq k-1$ for all $x\in X_1$, so (1.1) fails.

Moreover, the supremum in (1.1) may be attained at only one point. Indeed, take $X=X_1\cup\{p\}$, where $p\in\R^d\setminus H$. Since the restriction of $\pi_p$ to $H$ is locally bilipschitz, we have $\dimH\pi_p(Y)=\dimH Y$.

Nevertheless, if the hypotheses of Theorem \ref{thm:sets} are slightly strengthened, we have the following conclusion:
\begin{corollary}
Let $d\ge 2,1\le k\le d-1$, and $X,Y\subset\R^d$ be Borel sets. Assume that $\dimH X>k-1$ and $\dimH(X\setminus H)=\dimH X$ for every affine $k$-plane $H\subset\R^d$. Then, for every $\varepsilon>0$, the exceptional set
\[
E_{\varepsilon}:=\{x\in X:\ \dimH\pi_x(Y\setminus\{x\})\le\min\{\dimH Y,\frac{\dimH X+\dimH Y}{2},k\}-\varepsilon\}
\]
satisfies $\dimH(X\setminus E_{\varepsilon})=\dimH X$.
\end{corollary}
\begin{proof}
Assume to the contrary that $\dimH(X\setminus E_{\varepsilon})<\dimH X$. Then $\dimH E_{\varepsilon}=\dimH X>k-1$ and $E_{\varepsilon}$ cannot be contained in any $k$-plane by our hypotheses. Indeed, if $E_\varepsilon\subset H$ for some affine $k$-plane $H$, then $X\setminus H\subset X\setminus E_\varepsilon$, and hence
\[
\dimH(X\setminus E_\varepsilon)\ge\dimH(X\setminus H)=\dimH X,
\]
a contradiction. Hence, Theorem \ref{thm:sets} shows that there exists a point $x\in E_{\varepsilon}$ such that 
\begin{align*}
\dimH\pi_x(Y\setminus\{x\})>&\min\{\dimH Y,(\dimH E_{\varepsilon}+\dimH Y)/2,k\}-\varepsilon\\
  =&\min\{\dimH Y,(\dimH X+\dimH Y)/2,k\}-\varepsilon.
\end{align*}
This contradicts the definition of $E_{\varepsilon}$.
\end{proof}

In Theorem \ref{thm:sets}, we assume ``$X$ is not contained in any affine $k$-plane''. When we allow $X$ to be contained in some affine $k$-plane, we can still obtain a corresponding estimate. Furthermore, when $\dimH Y>k$, we can remove this assumption.
\begin{theorem}
Let $d\geq2$, $1\leq k\leq d-1$, and let $X,Y\subset\R^d$ be nonempty Borel sets. Assume that $X$ is contained in some affine $k$-plane $H$ and $\dimH X>k-1$. Then
\begin{equation}
   \sup_{x\in X}\dimH\pi_x(Y\setminus\{x\})\ge\min\{\dimH(Y\setminus H),\frac{\dimH X+\dimH(Y\setminus H)}{2},k\}.
\end{equation}
In particular, if $\dimH X>k-1$ and $\dimH Y>k$, then we still have
\[
  \sup_{x\in X}\dimH\pi_x(Y\setminus\{x\})\ge\min\{\frac{\dimH X+\dimH Y}{2},k\}.
\]
\end{theorem}
\begin{remark}
If we have already assumed that $X$ is not contained in any affine $k$-plane, then the condition $\dimH X>k-1$ is natural. In fact, when $0<\dimH X\le k-1$, let $1\le j\le k-1$ satisfy $j-1<\dimH X\le j$. Obviously, $X$ is not contained in any affine $j$-plane. Thus, we can apply Theorem \ref{thm:sets} with $k$ replaced by $j$. The same observation applies to Corollary 1.2. In the setting of Theorem 1.3, we can apply Theorem 1.3 with $k$ replaced by $j$ if $X$ is contained in some affine $j$-plane, and Theorem 1.1 otherwise.
\end{remark}

\subsection{Connections and applications}
In this subsection, we present three applications of our main results. Their proofs are given in Section 5.

A classical problem in projection theory is to estimate the Hausdorff dimension of the exceptional sets of radial projections. Such estimates are often equivalent to lower bounds for $\sup_{x\in X}\dimH\pi_x(Y\setminus\{x\})$. For an analogous equivalence in the setting of orthogonal projections, see \cite[Appendix C]{BBMO}. In our setting, Theorems 1.1 and 1.3 together are equivalent to the following trichotomy.
\begin{corollary}
Let $Y\subset\R^d$ be a Borel set with $\dimH Y>0$. Let $0\le\sigma<\min\{\dimH Y,d-1\}$ and define
\[
E_\sigma(Y):=\{x\in\R^d:\ \dimH\pi_x(Y\setminus\{x\})\le\sigma\}.
\]
Let $1\le k\le d-1$ be the unique integer such that $k-1\le\sigma<k$. Then exactly one of the following holds.
\begin{enumerate}[label=(\roman*)]
\item $E_\sigma(Y)$ is not contained in any $k$-plane, and
\[
\dimH E_\sigma(Y)\le\max\{k-1,2\sigma-\dimH Y\}.
\]
\item $E_\sigma(Y)$ is a proper subset of some $k$-plane $H\subset\R^d$. For every such $k$-plane $H$, we have $\dimH(Y\setminus H)>\sigma$ and 
\[
\dimH E_\sigma(Y)\le\max\{k-1,2\sigma-\dimH(Y\setminus H)\}.
\]
\item $E_\sigma(Y)=H$ for some $k$-plane $H$. This occurs if and only if $\dimH(Y\setminus H)\le\sigma$.
\end{enumerate}
\end{corollary}

Our second application is a sum-product type estimate. Orponen, Shmerkin and Wang \cite{OSW} proved that for any two Borel sets $A,B\subset\R$,
\[
\dimH\left(\frac{A-B}{A-B}\right)\ge\min\{\dimH A+\dimH B,1\}.
\]
The following result gives a higher dimensional generalization of this estimate.
\begin{corollary}
Let $d\ge2$ and $1\le k\le d-1$. Suppose $A_1,...,A_d,B_1,...B_d\subset\R$ are Borel sets with $\alpha_i=\dimH A_i>0$ and $\beta_i=\dimH B_i>0$. Let
\begin{gather*}
\mathcal S=\left\{\left(\frac{a_2-b_2}{a_1-b_1},...,\frac{a_d-b_d}{a_1-b_1}\right):\ a_i\in A_i,b_i\in B_i,a_1\neq b_1\right\}\\
\alpha=\sum_{i=1}^d\alpha_i,\qquad \beta=\sum_{i=1}^d\beta_i,
\end{gather*}
If $\alpha>k-1$, then we have
\begin{equation}
\dimH\mathcal S\ge\min\{\beta,\frac{\alpha+\beta}{2},k\}.
\end{equation}
\end{corollary}

Quantitative radial projection estimates also play an important role in the work of Orponen and Shmerkin on the $ABC$ sum-product problem and Furstenberg sets \cite{OS2}. It would be interesting to investigate whether higher-dimensional analogues of these estimates could lead to similar applications.

The last application is a generalization of the continuum version of Beck's theorem. The case $X=Y$ has been studied by Orponen, Shmerkin and Wang \cite{OSW}, Ren \cite{Ren}, and Bright and Marshall \cite{BM}. Given $X,Y\subset\R^d$, let $\mathcal L(X,Y)\subset\mathcal A(d,1)$ be the set of lines containing pairs of distinct points $(x,y)\in X\times Y$. The study of such line set estimates was also suggested by Bright and Marshall \cite[Remark 12]{BM}.
\begin{corollary}
Let $d\ge2$, $1\le k\le d-1$, and $X,Y\subset\R^d$ be Borel sets with $\dimH X>k-1$. Assume $\dimH(X\setminus H)=\dimH X$ for every affine $k$-planes $H\subset\R^d$. Then
\begin{equation}\label{eq:beck-one}
\dimH\mathcal L(X,Y)\ge\min\{2\dimH Y,\frac{3\dimH X+\dimH Y}{2},\dimH X+k,2k\}.
\end{equation}
If, in addition, $\dimH Y>k-1$, then
\begin{equation}\label{eq:beck-two}
\dimH\mathcal L(X,Y)\ge\min\{\frac{3m+M}{2},m+k,2k\},
\end{equation}
where
\[
m:=\min\{\dimH X,\dimH Y\},\qquad M:=\max\{\dimH X,\dimH Y\}.
\]
Moreover, the lower bound in \eqref{eq:beck-two} is sharp if and only if $M\le k+1$.
\end{corollary}

\subsection{Background on radial projections}
Throughout this subsection, let $d\ge 2$, $1\le k\le d-1$, and $s\in(k-1,d],\ t\in(0,d]$. Let $X,Y\subset\R^d$ be two Borel sets with $\dimH X=s,\ \dimH Y=t$, and $X$ is not contained in any affine $k$-plane. The study of radial projections goes back at least to Marstrand's 1954 paper \cite{Mar}. In 1954, he proved that if $Y\subset\mathbb R^2$ is a purely 1-unrectifiable Borel set with $0<\HH^1(Y)<\infty$, then
\[
\HH^1(\pi_x(Y\setminus\{x\}))=0
\]
for all $x\in\R^2\setminus E$, where $\dimH E\le1$. Initial research concerned questions about visibility and rectifiability. For many more results and questions, see Mattila's survey \cite[\S6]{Mat04} and Orponen's paper \cite{Orp}. However, when $t<d-1$, every radial projection of $Y$ has zero $\HH^{d-1}$-measure. This naturally leads to the question of how large the Hausdorff dimension of a radial projection of $Y$ can be, particularly when the centre is restricted to a given set $X$.

In the planar case, where $d=2$ and $k=1$, the first non-trivial lower bound was proven by Orponen \cite[Theorem 1.5]{Orp}:
\[
\sup_{x\in X}\dimH\pi_x(Y\setminus\{x\})\ge\frac{1}{2}t.
\]
Subsequently, Shmerkin \cite[Theorem 6.15]{Shm} obtained an $\varepsilon$-improvement over Orponen’s bound. More generally, he proved that if $s,t\in(d-2,d)$ and $X$ is not contained in any affine hyperplane, then
\[
\sup_{x\in X}\dimH\pi_x(Y\setminus\{x\})\ge\frac{d-1}{d}t+\eta_d(s,t),
\]
where $\eta_d(s,t)>0$. In 2021, Shmerkin and Wang \cite{SW} developed the thin-tubes method and a bootstrapping argument for improving the exponent. In 2022, Orponen, Shmerkin and Wang \cite{OSW} obtained the Kaufman type estimate:
\[
\sup_{x\in X}\dimH\pi_x(Y\setminus\{x\})\ge\min\{s,t,1\},
\]
and the Falconer type estimate: for $t>1$, in this case we can remove the assumption ``$X$ is not contained in any line'' and obtain
\[
\sup_{x\in X}\dimH\pi_x(Y\setminus\{x\})\ge\min\{s+t-1,1\}.
\]
The proof of Kaufman type estimate relies on an $\varepsilon$-improvement for the Furstenberg set estimates, due to Orponen and Shmerkin \cite{OS}. In 2023, the sharp Furstenberg set estimates was proved by Ren and Wang \cite{RW}, building on the work of Orponen and Shmerkin \cite{OS2}. This is a very deep result, which has played a key role in the resolution of many problems in geometric measure theory and harmonic analysis. In 2025, Cs\"ornyei and Stull \cite[Theorem 1.3]{CS} combined the sharp Furstenberg set estimates with an inequality for the Kolmogorov complexity of a line and proved
\[
\sup_{x\in X}\dimH\pi_x(Y\setminus\{x\})\ge\min\{t,\frac{s+t}{2},1\}.
\]
We give a combinatorial proof, following the ideas and approach of Orponen--Shmerkin--Wang, recovering the theorem of Cs\"ornyei and Stull.

In higher dimensions, Bright and Gan \cite{BG} established a Falconer type exceptional set estimate. More precisely, if $k<t\le k+1$, then for every $0<\sigma<k$,
\[
\dimH\{x\in\R^d\setminus Y:\ \dimH\pi_x(Y)<\sigma\}\le\max\{k+\sigma-t,0\}.
\]
Subsequently, Orponen, Shmerkin and Wang \cite{OSW} obtained the corresponding estimate for all centres by an integralgeometric argument. The exceptional set estimate is closely related to the following lower bound
\[
\sup_{x\in X}\dimH\pi_x(Y\setminus\{x\})\ge\min\{s+t-k,k\}.
\]
Bright, Fu and Ren \cite{BFR} established the latter estimate directly using incidence estimate and also explained the relationship between these two formulations. Moreover, in \cite{OSW} Orponen, Shmerkin and Wang prove a partial result for the Kaufman type estimate in higher dimension. The main difficulty arises when $t=\dimH Y$ is close to $k-1$. The full estimate was subsequently established by Ren \cite{Ren}:
\[
\sup_{x\in X}\dimH\pi_x(Y\setminus\{x\})\ge\min\{s,t,k\}.
\]
Our main results recover the above estimates and give a strict improvement when $s<t$ and $s+t<2k$.

\subsection{Thin tubes estimates}
As is often the case, we deduce the dimensional result from a corresponding discretized version. We recall the notion of thin tubes introduced by Shmerkin and Wang \cite{SW}, following the formulation of Orponen, Shmerkin and Wang \cite{OSW}. A finite Borel measure $\mu$ is $s$-Frostman if $\mu(B(x,r))\le C r^s$ for all $x$ and $0<r\le1$. An \emph{$r$-tube} is the $r$-neighbourhood of a line. For $G\subset\R^d\times\R^d$, let $G|_x=\{y:(x,y)\in G\}$ and $G|^y=\{x:(x,y)\in G\}$.

\begin{defn}[Thin tubes]\label{def:thin}
Let $K,\sigma\ge0$ and $c\in(0,1]$. Let $\mu,\nu\in\mathcal{P}(\R^d)$ with $\supp(\mu)=X$ and $\supp(\nu)=Y$. We say that $(\mu,\nu)$ has \emph{$(\sigma,K,c)$-thin tubes} if there exists a Borel set $G\subset X\times Y$ with $(\mu\times\nu)(G)\ge c$ with the following property. If $x\in X$, then
\begin{equation}\label{eq:tubes}
   \nu(T\cap G|_x)\le K\cdot r^\sigma\quad\text{for all $r>0$ and all $r$-tubes $T$ containing $x$}.
\end{equation}
We also say that $(\mu,\nu)$ has \emph{$\sigma$-thin tubes} if $(\mu,\nu)$ has $(\sigma,K,c)$-thin tubes for some $K,c>0$.
\end{defn}

Our main result on thin tubes is the following:
\begin{theorem}\label{thm:high}
Let $1\le k\le d-1$, $k-1<s\le d$, and $0<t\le d$. Let $\mu,\nu\in\mathcal P(\mathbb R^d)$ be $s$- and $t$-Frostman measures, respectively. Assume that
\begin{equation}\label{eq:flat}
        \mu(H)\nu(H)<1\quad\text{for every $k$-plane $H\subset\R^d$}.
\end{equation}
Then $(\mu,\nu)$ has $\sigma$-thin tubes for all $0\leq\sigma<\min\{t,(s+t)/2,k\}$.
\end{theorem}

\begin{remark}
As mentioned in \cite[Remark 2.3]{OSW}, if $(\mu,\nu)$ has $\sigma$-thin tubes for some $\sigma>0$, then there exists $x\in X$ such that $\HH^\sigma(\pi_x(Y\setminus\{x\}))>0$. It follows that
\[
\sup_{x\in X}\dimH\pi_x(Y\setminus\{x\})\ge \sigma.
\]
\end{remark}

Let us briefly outline the proof of Theorem \ref{thm:high}. We first establish the planar case in Section 2. Our proof is combinatorial and relies on the thin tubes estimate of Orponen, Shmerkin and Wang and the sharp Furstenberg set estimate.

Fix
\[
0<\sigma<\min\{t,\frac{s+t}{2},1\}.
\]
We start by applying the thin tubes estimate of Orponen, Shmerkin and Wang to the reversed pair $(\nu,\mu)$ with $a<u:=\min\{s,t,1\}$ sufficiently close to $u$. This gives a set $A\subset X\times Y$ of positive product measure. Roughly speaking, a pair $(x,y)\in A$ is called good if every $r$-tube $T$ containing both $x$ and $y$ has small $\nu$-mass on the fibre $A|_x$: $\nu(T\cap A|_x)\lesssim r^\sigma$. Assume to the contrary that the set of good pairs has small measure. By a pigeonhole argument, we can find a common scale $\delta$ and a large subset $Y_0\subset Y$ such that for each $y\in Y_0$, there is a family of $\sim M$ heavy $\delta$-tubes through $y$, which is a $(\delta,a)$-set. Here a tube $T$ is called heavy if $\nu(T)>\delta^\sigma$. Furthermore, $\mu(T\cap A|^y)\approx_{\delta} M^{-1}$ for each $y\in Y_0$ and each heavy tube $T$ containing $y$.

Using the $t$-Frostman condition on $\nu$, we extract a $(\delta,t)$-set from $Y_0$. Let $\mathcal T$ be the total heavy tubes. The sharp Furstenberg set estimate then gives
\[
|\mathcal T|_\delta\gtrsim_\varepsilon M\delta^{-\min\{t,(a+t)/2,1\}+\varepsilon}.
\]
However, an elementary counting argument shows that the number of heavy tubes cannot be very large,
\[
|\mathcal T|_\delta\cdot\frac{1}{M}\cdot\delta^\sigma\lessapprox_\delta\sum_{T\in\mathcal T}\mu(T)\nu(T)\lesssim 1.
\]
Note that $\min\{t,(u+t)/2,1\}=\min\{t,(s+t)/2,1\}>\sigma$, which leads to a contradiction.

In Section 3, we deduce the higher dimensional estimates from the planar case by following the integralgeometric argument of Orponen, Shmerkin and Wang \cite[Section 4]{OSW}, using Ren’s slicing theorem \cite{Ren}.

\subsection*{Independent work}
After completing the first draft of this paper, I learned from Bright that she and her collaborators, Ren and Wang, had independently and simultaneously developed very similar methods to prove the corresponding radial projection estimates and thin-tubes estimates \cite[Theorem 2 and 4]{BRW}. Their work also established quantitative Bourgain-type estimates for orthogonal projections, as well as a discretized radial slicing theorem. In this paper, we focus on applications to exceptional sets of radial projections, sum-product type estimate, and a continuum version of Beck’s theorem.

\subsection*{AI statement}
The main theorems in the paper are obtained through discussions between the author and ChatGPT; the core ideas are provided by the author, while the details of the proof are supplied by AI. The sharp example is constructed by AI based on an example of Mattila and Orponen. The author has verified and substantially rewritten all AI-generated content.

\subsection*{Acknowledgments}
I would like to thank Paige Bright for the stimulating discussions and for her detailed and helpful comments and suggestions on an earlier version of this paper. I am also grateful to Professor Tuomas Orponen for introducing us. I am especially grateful to Professor Yuan Zhou for his continued support and guidance, and the organisers and participants of the Advanced Seminar on Harmonic Analysis at Peking University for providing a good mathematical environment.

\subsection*{Notation}
Let $(X,d)$ be a metric space. If $A\subset X$ is a bounded set and $r>0$, we write $|A|_r$ for the $r$-covering number of $A$. Cardinality is denoted $|A|$.

If $A,B$ are positive numbers, then $A\lesssim B$ means that $A\le CB$ for some constant $C$, while $A\gtrsim B,A\sim B$ stand for $B\lesssim A,A\lesssim B\lesssim A$. If the implicit constant depends on a parameter $\varepsilon$, we write $A\lesssim_\varepsilon B$.

If $\mu$ is a positive finite measure on $\R^d$ and $s\ge0$, the $s$-energy of $\mu$ is defined by
\[
I_s(\mu)=\iint |x-y|^{-s}d\mu(x)d\mu(y) \in(0,\infty].
\]
The Grassmannian of linear $m$-planes in $\R^d$ will be denoted by $\mathcal{G}(d,m)$. We endow $\mathcal{G}(d,m)$ with the natural Borel probability measure $\gamma_{d,m}$ invariant under the action of the orthogonal group. Similarly, the Grassmannian of affine $m$-planes in $\R^d$ is denoted by $\mathcal{A}(d,m)$ and the natural isometry-invariant measure on it by $\lambda_{d,m}$.  Furthermore, there is a natural metric on $\mathcal A(d,m)$. See e.g. \cite[Chap. 3]{Mat} for their definitions.

Given $V\in G(d,m)$, let $P_V:\ \R^d\to V$ denote the orthogonal projection onto $V$. We write $P_V(\mu)$ for the pushforward of $\mu$ under $P_V$. Given a finite Borel measure $\mu$ on $\R^d$, $V\in G(d,m)$ and $x\in V^\perp$, we denote the sliced measure of $\mu$ on $V+x$ by $\mu_{V,x}$. We extend the definition to $x\in\R^d$ by setting $\mu_{V,x}=\mu_{V,P_{V^\perp}(x)}$. See \cite[Chap. 10]{Mat} for the definition and key properties of sliced measures.

\section{Estimates in the plane}\label{sec:plane}

We first prove the planar case of Theorem \ref{thm:high}.

\begin{theorem}\label{thm:radial}
Let $0<s,t\leq2$. Let $\mu,\nu\in\mathcal P(\R^2)$ be $s$- and $t$-Frostman measures, respectively. Assume that $\mu(\ell)\nu(\ell)<1$ for every line $\ell\subset\R^2$. Then $(\mu,\nu)$ has $\sigma$-thin tubes for every $0\leq\sigma<\min\{t,(s+t)/2,1\}$.
\end{theorem}

\subsection{Preliminaries}
In order to prove Theorem \ref{thm:radial}, we need two black boxes. The first one is the discretized Kaufman estimate for radial projections \cite[Corollary 2.25]{OSW}. The second one is the sharp Furstenberg set estimate.

\begin{prop}[\cite{OSW}, Corollary 2.25]\label{osw}
Let $s\in(0,1]$, and let $\mu,\nu\in\mathcal{P}(\R^2)$ be $s$-Frostman measures. Assume that $\mu(\ell)\nu(\ell)<1$ for every line $\ell\subset\R^2$. Then $(\mu,\nu)$ has $\sigma$-thin tubes for all $0\le\sigma<s$.
\end{prop}
Note that Proposition \ref{osw} is precisely the special case of Theorem 2.1 where $0<s=t\le1$.

Next, we discuss the discretized Furstenberg set estimate. We need to introduce the notion of $(\delta,s,C)$-sets.
\begin{defn}[$(\delta,s,C)$-sets]\label{s-dim}
Let $(X,d)$ be a metric space and $P\subset X$ be a set. Let $\delta,C>0$ and $s\ge0$. We say that $P$ is a \emph{$(\delta,s,C)$-set} if
\[
|P\cap B(x,r)|_\delta\le Cr^s|P|_\delta\quad\text{for all}\ x\in X,\ r\ge\delta.
\]
\end{defn}
Recall a $\delta$-tube stands for the $\delta$-neighborhood of some line $\ell\in\mathcal{A}(2,1)$. A family of $\delta$-tubes $\mathcal{T}=\{N_{\delta}(\ell):\ell\in\mathcal{L}\}$ is called a $(\delta,s,C)$-set if the line family $\mathcal{L}$ is a $(\delta,s,C)$-set. Similarly, we define the $\delta$-covering number $|\mathcal{T}|_\delta$ to be $|\mathcal{L}|_\delta$.

We can now state the sharp Furstenberg set estimate in our language.
\begin{theorem}[\cite{RW}, Theorem 4.1]\label{lem:rw}
Let $0<s\le1$ and $0<t\le2$. For every $\varepsilon>0$, there exists $\eta=\eta(s,t,\varepsilon)>0$ such that the following holds for all $\delta<\delta_0(s,t,\varepsilon)$. Let $P\subset[0,1]^2$ be a
$(\delta,t,\delta^{-\eta})$-set, and for each $p\in P$ there is a $(\delta,s,\delta^{-\eta})$-set $\mathcal{T}_p$ consisting of essentially distinct $\delta$-tubes passing through $p$ with $|\mathcal{T}_p|\sim M$. Then
\begin{equation}
\Big|\bigcup_{p\in P} \mathcal{T}_p\Big|_\delta\gtrsim_{\varepsilon}M\delta^{-\min\{t,\frac{s+t}{2},1\}+\varepsilon}.
\end{equation}
\end{theorem}

\subsection{Proof of Theorem \ref{thm:radial}}\label{sec:rich}
Let $X=\supp(\mu)$ and $Y=\supp(\nu)$. The case $\sigma=0$ is trivial, so we assume $\sigma>0$. Write $u=\min\{s,t,1\}$ and note that
\[
 \min\{t,\frac{u+t}{2},1\}=\min\{t,\frac{s+t}{2},1\}>\sigma.
\]
Thus we can find $0<a<u$ such that $\sigma<\min\{t,(a+t)/2,1\}$. Applying Proposition \ref{osw} to $(\nu,\mu)$, there exists a Borel set $A\subset X\times Y$ with $(\mu\times\nu)(A)>0$ such that for any $y\in Y$,
\begin{equation}
\mu(T\cap A|^y)\le K\cdot r^a \quad \text{all $r>0$ and all $r$-tubes $T$ containing $y$.}
\end{equation}
By restricting $\mu$ and $\nu$ to two sufficiently small separated balls, we may assume that $X,Y\subset[0,1]^2$, $\dist(X,Y)\ge C^{-1}$ for some absolute constant $C$ and every line meeting both $X$ and $Y$ has slope in $[-1,1]$.. Clearly, (2.2) remains valid with a possibly different
constant.

Let $\delta\in2^{-\mathbb N}$ and let $\mathcal T^\delta$ denote the collection of all dyadic $\delta$-tubes, as defined in \cite[Definition 2.10]{OS}. We shall only use the following properties.
\begin{enumerate}[label=(\roman*)]
  \item Fix two distinct dyadic $\delta$-square $Q_1,Q_2$, we have $|\{T\in\mathcal{T}^\delta:\ T\cap Q_1,T\cap Q_2\neq\varnothing\}|\le 10/\dist(Q_1,Q_2)$, where $\dist(Q_1,Q_2)$ denotes the distance between their midpoints. In particular, since $|x-y|\gtrsim 1$ for all $(x,y)\in X\times Y$, there are at most $O(1)$ dyadic $\delta$-tubes containing both $x$ and $y$. 
  \item For any $T\in\mathcal{T}^\delta$ intersecting $[0,1]^2$, there is an ordinary $C\delta$-tube $T^{\mathrm{ord}}$ such that $T\cap [0,1]^2\subset T^{\mathrm{ord}}$.
  \item For every $x\in X$ and any $r>0$, if $T^{\mathrm{ord}}$ is an ordinary $r$-tube containing $x$, then there are a dyadic number $\delta\sim r$ and $O(1)$ dyadic $\delta$-tubes containing $x$ whose union covers $T^{\mathrm{ord}}\cap Y$.
\end{enumerate}
We define the set of \emph{good pairs} of points as follows: fix a large constant $K'>1$ to be determined in a moment, let
\[
G:=\{(x,y)\in A:\ \nu(T\cap A|_x)\le K'\delta^\sigma\ \text{for all dyadic $\delta$ and $T\in \mathcal{T}^\delta$ containing $x,y$}\}.
\]
We claim that
\[
\nu(T\cap G|_x)\lesssim K'r^\sigma
\]
for every $x\in X$ and every ordinary $r$-tube $T$ containing $x$. Indeed, by (iii) there exist a dyadic number $\delta\sim r$ and $O(1)$ dyadic $\delta$-tubes $T_1,\ldots,T_N$ containing $x$ such that
\[
T\cap Y\subset\bigcup_{i=1}^N T_i.
\]
For each $i$ such that $T_i\cap G|_x\neq\varnothing$, choose $y_i\in T_i\cap G|_x$. Since $(x,y_i)\in G$ and $T_i$ containing both $x$ and $y_i$, the definition of $G$ gives
\[
\nu(T_i\cap G|_x)\le\nu(T_i\cap A|_x)\le K'\delta^\sigma.
\]
Summing over $i$ proves the claim.

We now claim that
\[
(\mu\times\nu)(A\setminus G)\le(\mu\times\nu)(A)/2.
\]
Once it is established, we have proved $(\mu,\nu)$ has $\sigma$-thin tubes. For each $\delta\in 2^{-\mathbb{N}}$, a dyadic $\delta$-tube $T$ is called a \emph{heavy tube} if $\nu(T)>\delta^\sigma$. Denoted by $\mathcal{T}_\delta\subset\mathcal{T}^\delta$ the family of all heavy tubes, and define the set of \emph{bad pairs} of points by
\[
H_\delta:=\{(x,y)\in A:\ x,y\in T\ \text{for some $T\in\mathcal{T}_\delta$}\}=A\cap\bigcup_{T\in\mathcal{T}_\delta}(T\times T).
\]
For any $(x,y)\in A\setminus G$, there are $\delta\in 2^{-\mathbb{N}}$ and $T\in\mathcal{T}^\delta$ containing $x,y$ such that $\nu(T\cap A|_x)>K'\delta^\sigma$. Since $\nu(\R^2)\le1$, we have $\delta<(K')^{-1/\sigma}$. Take $K'=2^{N\sigma}\ge 1$, where $N$ is a sufficiently large integer to be determined later. It follows that
\[
\nu(T)>K'\delta^\sigma\ge\delta^\sigma,\quad\text{and then}\quad A\setminus G\subset \bigcup_{\text{dyadic $\delta<2^{-N}$}}H_{\delta}.
\]

Assume to the contrary that $(\mu\times\nu)(A\setminus G)>(\mu\times\nu)(A)/2>0$. By the pigeonhole principle, there exists some dyadic number $\delta<2^{-N}$ such that $(\mu\times\nu)(H_\delta)>c(\log\delta^{-1})^{-2}(\mu\times\nu)(A)>0$ for some absolute constant $c>0$. Recall for any $(x,y)\in X\times Y$, we have $|\{T\in\mathcal{T}^\delta:\ x,y\in T\}|\lesssim 1$. Hence, for each fixed $y\in Y$ and $x\in X$,
\[
1_{H_\delta|^y}(x)\le\sum_{T\in\mathcal T_\delta}1_T(y)1_{T\cap A|^y}(x)\lesssim 1_{H_\delta|^y}(x).
\]
Integrating with respect to $\mu$ gives
\begin{equation}
\mu(H_\delta|^y)\le\sum_{T\in\mathcal{T}_\delta}1_T(y)\mu(T\cap A|^y)\lesssim\mu(H_\delta|^y).
\end{equation}
Moreover, for any interval $I$ of length $r\in(\delta, 1)$, denoted by $\sigma(T)$ the slope of dyadic tube $T$, by (2.2) we have
\begin{equation}
\sum_{\substack{T\in\mathcal{T}_\delta\\\sigma(T)\in I}}1_T(y)\mu(T\cap A|^y)\lesssim \mu(\textbf{T}_I\cap A|^y)\lesssim Kr^a,
\end{equation}
where $\textbf{T}_I$ is an ordinary $Cr$-tube containing $y$ and $T\cap[0,1]^2$ for all $T\in\mathcal T_\delta$ such that $y\in T$ and $\sigma(T)\in I$. We first construct a family of dyadic $\delta$-tubes $\mathcal T_y$, which are $(\delta,a)$-sets for most $y\in Y$. Since there are $O(\delta^{-1})$ dyadic $\delta$-tubes containing each $y\in Y$, the contribution of those tubes satisfying $\mu(T\cap A|^y)<\delta^2$ is $O(\delta)$, which is negligible for sufficiently small $\delta$. By assumption and (2.3),
\begin{align*}
  \frac{c(\mu\times\nu)(A)}{(\log\delta^{-1})^2}<&\int\sum_{\substack{T\in\mathcal{T}_\delta\\\mu(T\cap A|^y)\ge\delta^2}}1_T(y)\mu(T\cap A|^y)d\nu(y)\\
  =&\sum_{\text{dyadic $\lambda\in[\delta^2,1]$}}\int\sum_{\substack{T\in\mathcal{T}_\delta\\\lambda\le\mu(T\cap A|^y)<2\lambda}}1_T(y)\mu(T\cap A|^y)d\nu(y).
\end{align*}
By the pigeonhole principle, there is a dyadic $\lambda\in[\delta^2,1]$ such that
\[
\frac{(\mu\times\nu)(A)}{(\log\delta^{-1})^3}\lesssim\int\sum_{\substack{T\in\mathcal{T}_\delta\\\lambda\le\mu(T\cap A|^y)<2\lambda}}1_T(y)\mu(T\cap A|^y)d\nu(y).
\]
By (2.3) again, the integrand $\lesssim 1$. Therefore we can find a subset $Y_0\subset Y$ with $\nu(Y_0)\gtrsim(\mu\times\nu)(A)/(\log\delta^{-1})^3$ such that for all $y\in Y_0$,
\begin{equation}
\sum_{\substack{T\in\mathcal{T}_\delta\\\lambda\le\mu(T\cap A|^y)<2\lambda}}1_T(y)\mu(T\cap A|^y)\gtrsim\frac{(\mu\times\nu)(A)}{(\log\delta^{-1})^3}.
\end{equation}
For each $y\in Y_0$, define
\[
\mathcal{T}_y:=\{T\in\mathcal{T}_\delta:\ y\in T,\ \lambda\le\mu(T\cap A|^y)<2\lambda\}.
\]
Then we have
\[
|\mathcal{T}_y|\ge c\lambda^{-1}(\log\delta^{-1})^{-3}(\mu\times\nu)(A)=:M.
\]
Select any $M$ tubes from $\mathcal{T}_y$, and still denote the resulting set as $\mathcal{T}_y$. By (2.4), for any interval $I$ of length $r\in(\delta,1)$, we have
\[
\lambda|\{T\in\mathcal{T}_y:\ \sigma(T)\in I\}|\le\sum_{\substack{T\in\mathcal{T}_y\\\sigma(T)\in I}}\mu(T\cap A|^y)\le Kr^a=\lambda\left[\frac{K(\log\delta^{-1})^3}{c(\mu\times\nu)(A)}\right]r^a|\mathcal{T}_y|.
\]
By \cite[Corollary 2.12]{OS}, we conclude that $\mathcal{T}_y$ is a $(\delta,a,O(K_0))$-set, where $K_0=K(\log\delta^{-1})^3/(\mu\times\nu)(A)$. Furthermore, for each $T\in\mathcal{T}_y$,
\begin{equation}
\mu(T)\ge\lambda,\qquad\nu(T)>\delta^\sigma.
\end{equation}

Next, we construct a $(\delta,t)$-set from $Y_0$. Recalling $\nu(Y_0)\gtrsim(\mu\times\nu)(A)/(\log\delta^{-1})^3$, we deduce from the mass distribution principle and the $t$-Frostman assumption on $\nu$ that $\HH^t_\infty(Y_0)\gtrsim(\mu\times\nu)(A)/(\log\delta^{-1})^3$. By the discrete form of Frostman's Lemma \cite[Proposition A.1]{FO}, there exists a $\delta$-separated $(\delta,t,O(C_0))$-set $P\subset Y_0$, where $C_0=(\log\delta^{-1})^3/(\mu\times\nu)(A)$. We shall apply the sharp Furstenberg set estimate to $P$ and $\mathcal{T}$, where $\mathcal{T}:=\cup_{p\in P}\mathcal{T}_p$. Choose
\[
0<\varepsilon<\frac{1}{2}(\min\{t,\frac{a+t}{2},1\}-\sigma),
\]
and let $\eta=\eta(a,t,\varepsilon)>0$ be the parameter in Theorem \ref{lem:rw}. By the definition of $K_0$ and $C_0$, we can choose $N$ to be sufficiently large such that, for all $\delta < 2^{-N}$, both $O(K_0)$ and $O(C_0)$ are less than $\delta^{-\eta}$. Therefore, Theorem \ref{lem:rw} shows that
\begin{equation}
|\mathcal{T}|_\delta\gtrsim_\varepsilon M\delta^{-\min\{t,\frac{a+t}{2},1\}+\varepsilon}.
\end{equation}
On the other hand, by (2.6) we get
\begin{equation}
|\mathcal{T}|_\delta \lambda\delta^{\sigma}\le\sum_{T\in\mathcal{T}}\mu(T)\nu(T)=\int |\{T\in\mathcal{T}:\ x,y\in T\}|d\mu(x)d\nu(y)\lesssim 1.
\end{equation}
Combining (2.7) and (2.8), we obtain
\[
0<C(\mu\times\nu)(A)\le(\log\delta^{-1})^3\delta^{\frac{1}{2}(\min\{t,\frac{a+t}{2},1\}-\sigma)},
\]
which is a contradiction provided that $N$ is sufficiently large, depending on $a,t,\sigma,K$ and $(\mu\times\nu)(A)$. This completes the proof.

\begin{remark}
The proof of \cite[Corollary 25]{BRW} also combines the thin tubes estimate of Orponen--Shmerkin--Wang with the sharp Furstenberg set estimate. One minor difference lies in the definition of a heavy tube. In \cite{BRW}, heaviness is defined fibrewise, whereas in our argument it is determined by the total mass of the tube.
\end{remark}

\begin{remark}
With a few minor modifications, we can actually prove the following conclusion.
Let $0<t\le 2$ and $0<a<1$. Let $\mu,\nu\in\mathcal{P}([0,1]^2)$ with $\supp(\mu)\subset X$ and $\supp(\nu)\subset Y$. Assume that $\dist(X,Y)\ge C^{-1}$ for some constant $C\ge1$, and $\nu$ is $t$-Frostman with constant $C_\nu$. Let $A\subset X\times Y$ be a Borel set with $(\mu\times\nu)(A)>0$. Assume that for every $y\in Y$,
\[
  \mu(T\cap A|^y)\le Kr^a,\qquad\text{for all $r>0$ and all $r$-tubes $T$ containing $y$}.
\]

Given
\[
  0<\sigma<\min\{t,\frac{a+t}{2},1\},
\]
and for each $\delta\in 2^{-\mathbb{N}}$, define
\[
  \mathcal{T}_\delta:=\{T\in\mathcal T^\delta:\nu(T)\ge\delta^\sigma\},\qquad H_\delta:=A\cap\bigcup_{T\in\mathcal{T}_\delta}(T\times T).
\]
Then there exist $\kappa=\kappa(a,t,\sigma)>0$ and $\delta_0=\delta_0(a,t,\sigma,C,C_\nu,K)>0$ such that, for every dyadic $0<\delta<\delta_0$, we have
\[
  (\mu\times\nu)(H_\delta)<\delta^\kappa.
\].

Indeed, assume that $(\mu\times\nu)(H_\delta)\ge\delta^\kappa$. Repeating the pigeonhole argument above, we obtain $M\sim\lambda^{-1}(\mu\times\nu)(H_\delta)(\log\delta^{-1})^{-1}$ and $\nu(Y_0)\ge(\mu\times\nu)(H_\delta)(\log\delta^{-1})^{-1}$. Choosing $\kappa>0$ sufficiently small, we can still apply Theorem \ref{lem:rw}. Combining the resulting estimate with (2.8)
gives
\[
\delta^\kappa\le(\mu\times\nu)(H_\delta)\lesssim_\varepsilon(\log\delta^{-1})
\delta^{\min\{t,(a+t)/2,1\}-\sigma-\varepsilon},
\]
a contradiction.

This result certainly provides a more refined estimate for the ``bad pairs'' consisting of pairs of points contained within ``heavy tubes'' at fine scales. In the proof of the theorem, we only require the mass of these bad pairs to be less than half of the total mass. The refinement here means that the estimate gives a power bound for the mass of bad pairs at each small scale, and the scale threshold $\delta_0$ is independent of $(\mu\times\nu)(A)$. In particular,
\[
(\mu\times\nu)\Big(\bigcup_{\text{dyadic }\delta\le\rho}H_\delta\Big)\lesssim_\kappa \rho^\kappa,
\]
for every $0<\rho<\delta_0$.

\end{remark}

\section{Higher dimensions}\label{sec:high}
In this section, we first deduce the higher dimensional thin tubes estimates from the planar result. Both the argument below and the one outlined in \cite[Section 3.2]{BRW} follow the integralgeometric
argument of Orponen, Shmerkin and Wang \cite[Section 4]{OSW}, using the planar thin tubes
estimate and Ren's slicing theorem \cite[Corollary 1.2]{Ren}. We include the details for completeness.

For the convenience of the reader, we restate Theorem 1.9.
\begin{theorem}
Let $1\le k\le d-1$, $k-1<s\le d$, and $0<t\le d$. Let $\mu,\nu\in\mathcal P(\mathbb R^d)$ be $s$- and $t$-Frostman measures, respectively. Assume that
\begin{equation}
        \mu(H)\nu(H)<1\quad\text{for every $k$-plane $H\subset\R^d$}.
\end{equation}
Then $(\mu,\nu)$ has $\sigma$-thin tubes for all $0\leq\sigma<\min\{t,(s+t)/2,k\}$.
\end{theorem}

First, we reduce to the case $t>k-1$ and $d=k+1$.
\begin{prop}
Theorem 3.1 follows from its special case $t>k-1$ and $d=k+1$.
\end{prop}
\begin{proof}
First assume that we have proved Theorem 3.1 when $t>k-1$. Then when $0<t\le k-1$, suppose $j-1<t\le j$ for some $j\in\{1,...,k-1\}$. Since $s>j$, $\mu(H)=0$ for every affine $j$-plane. So we can apply Theorem 3.1 for such $j$ and obtain $(\mu,\nu)$ has $\sigma$-thin tubes for all $0\le\sigma<\min\{t,(s+t)/2,j\}=t=\min\{t,(s+t)/2,k\}$. Therefore, we assume throughout that $t>k-1$.

Next, we prove the remaining part of the proposition. More precisely, we will establish the following: let $0<k<d$ and assume that Theorem 3.1 holds in $\R^d$ for this $k$. Then it also holds in $\R^{d+1}$ with the same value of $k$. In particular, if the theorem holds for the value $k=d-1$ in some $\R^d$, then it also holds for $k=d-1$ in every $\R^D$ for $D\ge d$.

Fix $\sigma<\min\{t,(s+t)/2,k\}$, choose
\[
k-1<u<\min\{s,d\},\quad k-1<v<\min\{t,d\},\quad \sigma<\min\{v,(u+v)/2,k\}.
\]
By the Marstrand--Mattila projection theorem \cite[Theorem 5.9 (a)]{Mat15}, we have
\[
I_u(P_V(\mu)),\ I_v(P_V(\nu))<\infty
\]
for $\gamma_{d+1,d}$-almost every $V\in\mathcal{G}(d+1,d)$.

We need to verify that condition (3.1) holds for $(P_V(\mu),P_V(\nu))$. Note that $\mu(H)\nu(H)<1$ for every $k$-plane $H\subset\R^{d+1}$ is equivalent to $\supp(\mu)\cup\supp(\nu)$ is not contained in any $k$-plane in $\R^{d+1}$, we can pick $x_0,...,x_{k+1}\in\supp(\mu)\cup\supp(\nu)$ which are affine independent. So $\Delta:=\mathrm{conv}\{x_0,...x_{k+1}\}$ is a $(k+1)$-simplex. Suppose $V=\theta^{\perp}$ for some $\theta\in\mathbb{S}^d$. Notice that, 
\begin{align*}
& P_V(\supp(\mu)\cup\supp(\nu)) \text{ is contained in some affine }
  k\text{-plane in } V
\\
\Longrightarrow\ &
P_V(\Delta) \text{ is degenerate, i.e., }
\dim P_V(\Delta) \le k
\\
\Longleftrightarrow\ &
\ker P_V \cap W \neq \{0\},
\quad \text{where }
W := \operatorname{span}
\{x_1-x_0,\ldots,x_{k+1}-x_0\}
\\
\Longleftrightarrow\ &
\theta \in W.
\end{align*}
Since $\dim W=k+1\le d$, we have $\HH^d(W\cap\mathbb S^d)=0$. Therefore the exceptional set has zero $\gamma_{d+1,d}$-measure. In other words, $P_V(\supp(\mu)\cup\supp(\nu))$ is not contained in any $k$-plane in $V$ for $\gamma_{d+1,d}$-almost every $V\in\mathcal{G}(d+1,d)$. After restricting $P_V(\mu)$ and $P_V(\nu)$ to subsets with large measure, we may assume that they are $u$- and $v$-Frostman, respectively. Furthermore, since affine
independence is stable under small perturbations, these restrictions can be chosen so that the union of their supports is still not contained in any affine $k$-plane.

Now the case in $\R^d$ for value $k$ of Theorem 3.1 gives $(P_V(\mu),P_V(\nu))$ has $\sigma$-thin tubes for $\gamma_{d+1,d}$-almost every $V\in\mathcal{G}(d+1,d)$. Fix such a $V$, by definition, there exists a Borel set $G\subset P_V(\supp(\mu))\times P_V(\supp(\nu))$ with $P_V(\mu)\times P_V(\nu)(G)>0$ such that, if $z\in P_V(\supp(\mu))$, then
\[
P_V(\nu)(T\cap G|_z)\lesssim r^\sigma,\quad\text{for all $r>0$ and all $r$-tubes $T$ containing $z$}.
\]
Take $G_0=(P_V\times P_V)^{-1}(G)\cap(\supp(\mu)\times\supp(\nu))$, then $(\mu\times\nu)(G_0)>0$. For every $x\in\supp(\mu)$ and every $r$-tube $T$ containing $x$, the set $P_V(T)$ is contained in an $r$-tube $T'\subset V$ containing $P_V(x)$. Consequently,
\[
\nu(T\cap G_0|_x)\le P_V(\nu)(T'\cap G|_{P_V(x)})\lesssim r^\sigma.
\]
It follows that $(\mu,\nu)$ has $\sigma$-thin tubes.
\end{proof}

It remains to prove the 1-codimensional case. To apply the planar estimate, we need the following Ren's slicing theorem.
\begin{prop}[\cite{Ren}, Corollary 1.2]
Let $s\in(d-2,d]$, then there exists $\varepsilon(s,d)>0$ such that the following holds. Let $\mu,\nu\in\mathcal{P}(\R^d)$ with disjoint supports that satisfy $I_s(\mu)<\infty$ and $I_s(\nu)<\infty$. Assume moreover that $\mu(H)\nu(H)<1$ for every affine $(d-1)$-plane $H\subset\R^d$. Assume also that $\dimH\supp(\nu)<s+\varepsilon(s,d)$. Then, possibly after restricting $\mu$ and $\nu$ to subsets of positive measure, for $\lambda_{d,2}$-almost every affine $2$-plane $W$ such that both $\mu_W$ and $\nu_W$ are nontrivial, we have
\[
\mu_W(\ell)\nu_W(\ell)<\mu_W(\R^d)\nu_W(\R^d),\quad\text{for every line $\ell\subset W$}.
\]
Moreover, one can take $\varepsilon(s,d)$ to be arbitrarily close to $s-(d-2)$.
\end{prop}

We also recall \cite[Theorem 6.7]{SW}, which provides the mechanism to upgrade ``thin tubes'' information from lower to higher dimensions:
\begin{prop}[\cite{SW}, Theorem 6.7]
Let $\mu,\nu\in\mathcal{P}(\R^d)$ be measures with $I_s(\mu)<\infty$ and $I_s(\nu)<\infty$ with $s\in(k,k+1]$ for some $k\in\{1,...,d-2\}$. Suppose that there is $\sigma>0$ such that the sliced measures $(\mu_{V,x},\nu_{V,x})$ have $\sigma$-thin tubes for $(\gamma_{d,d-k}\times\mu)$-almost all $(V,x)$. Then $(\mu,\nu)$ has $(\sigma+k)$-thin tubes.
\end{prop}

\begin{proof}[Proof of Theorem 3.1]
Fix $\sigma<\min\{t,(s+t)/2,d-1\}$, choose $u,v$ such that
\[
d-2<u<s,\quad d-2<v<t,\quad \sigma<\min\{v,(u+v)/2,d-1\}.
\]
It follows from the proof of \cite[Claim 4.9]{OSW} that for $(\gamma_{d,2}\times\mu)$-almost every $(V,x)$,
\[
I_{u-(d-2)}(\mu_{V,x})<\infty\quad\text{and}\quad I_{v-(d-2)}(\nu_{V,x})<\infty.
\]
Following the convention of Shmerkin and Wang \cite{SW}, we may assume throughout that both sliced measures are nontrivial.

Next we claim that for $(\gamma_{d,2}\times\mu)$-almost every $(V,x)$, the following holds:
\[
\mu_{V,x}(\ell)\nu_{V,x}(\ell)<\mu_{V,x}(\R^d)\nu_{V,x}(\R^d)\quad\text{for every line $\ell\subset V+x$}.
\]
To prove this, since $\mu(H)\nu(H)<1$, after restricting and normalizing $\mu$ and $\nu$ to subsets, we may assume $\supp(\mu)\cap\supp(\nu)=\varnothing$. If $\mu(H)>0$ or $\nu(H)>0$ for some affine $(d-1)$-plane $H$, the same argument in the proof of \cite[Corollary 9.2]{Ren} gives for all $(V,x)$, $\mu_{V,x}(\ell)\nu_{V,x}(\ell)<\mu_{V,x}(\R^d)\nu_{V,x}(\R^d)$ for every line $\ell\subset V+x$. So we assume $\mu(H)=\nu(H)=0$ for every affine $(d-1)$-plane $H\subset\R^d$. Let $\dim_*(\mu)$ be the lower Hausdorff dimension of $\mu$ defined by
\[
\dim_*(\mu):=\inf\{\dimH A:\ \mu(A)>0\}.
\]
Since the conclusion of Proposition 3.3 is symmetric in $\mu$ and $\nu$, we may assume that $\dim_*(\mu)\ge\dim_*(\nu)$. Thus the Frostman condition of $\nu$ implies $\dim_*(\nu)\ge t>d-2$. Let
\[
\varepsilon(q,d)\in [\frac{q-(d-2)}{2},q-(d-2)]
\]
be the parameter from Proposition 3.3. Choose $q>d-2$ such that
\[
q<\dim_*(\nu)<q+\varepsilon(q,d),
\]
there is a compact set $K\subset\supp(\nu)$ such that 
\[
\nu(K)>0,\quad\dimH K<q+\varepsilon(q,d).
\]
Since $q<\dim_*(\nu)\le\dim_*(\mu)$, after restricting $\mu$ and $\nu$ to subsets of positive measure, we have $I_q(\mu)<\infty$ and $I_q(\nu)<\infty$. Finally, the condition $\mu(H)=0=\nu(H)$ for every affine $(d-1)$-plane $H$ holds throughout the above process. By Proposition 3.3, for $\lambda_{d,2}$-almost every affine 2-plane $W$, we have $\mu_{V,x}(\ell)\nu_{V,x}(\ell)<\mu_{V,x}(\R^d)\nu_{V,x}(\R^d)$ for every line $\ell\subset V+x$. Notice that $F(\gamma_{d,2}\times\mu)\ll\lambda_{d,2}$, where $F(V,x)=V+x$, we prove the claim.

Finally, applying Theorem \ref{thm:radial} to the sliced measures $(\mu_{V,x},\nu_{V,x})$, we conclude that $(\mu_{V,x},\nu_{V,x})$ have $\beta$-thin tubes for all $0\le\beta<\min\{v-(d-2),(u-(d-2)+v-(d-2))/2,1\}$. Applying Proposition 3.4 with $k=d-2$, we get $(\mu,\nu)$ has $\beta$-thin tubes for all
\[
0\le\beta<\min\{v-(d-2),\frac{u-(d-2)+v-(d-2)}{2},1\}+d-2=\min\{v,\frac{u+v}{2},d-1\}.
\]
Recall $\sigma<\min\{v,(u+v)/2,d-1\}$, $(\mu,\nu)$ has $\sigma$-thin tubes.
\end{proof}

\subsection{Proof of the main theorems}
In this section, we deduce the dimensional results Theorem \ref{thm:sets} and Theorem 1.3 from the thin tubes estimate in Theorem \ref{thm:high}. The process is standard.

\begin{proof}[Proof of Theorem \ref{thm:sets}]
Suppose $X$ is not contained in any $k$-plane. By Frostman's lemma, for any $k-1<s<\dimH X,0<t<\dimH Y$, there are two probability measures $\mu.\nu$ with $\supp(\mu)\subset X$ and $\supp(\nu)\subset Y$ such that $\mu$ is $s$-Frostman and $\nu$ is $t$-Frostman.

If $\mu(H)\nu(H)<1$ for every affine $k$-plane $H\subset\R^d$, Theorem \ref{thm:high} gives $(\mu,\nu)$ has $\sigma$-thin tubes for all $0\le\sigma<\min\{t,(s+t)/2,k\}$. Hence,
\[
\sup_{x\in X}\dimH\pi_x(Y\setminus\{x\})\ge\sigma.
\]
Letting $\sigma\nearrow\min\{t,(s+t)/2,k\}$ completes the proof in this case.

Otherwise, $\mu(H)\nu(H)=1$ for some affine $k$-plane $H\subset\R^d$. Since $X$ is not contained in $H$, there exist $x\in X\setminus H$ and a compact set $K\subset Y\cap H$ with $\nu(K)>0$. Hence $\pi_x|_K$ is a bilipschitz map, and then
\[
\sup_{x\in X}\dimH\pi_x(Y\setminus\{x\})\ge\dimH\pi_x(K)=\dimH(K)\ge t\ge\min\{t,\frac{s+t}{2},k\}.
\]
Finally, let $s\nearrow\dimH X$ and $t\nearrow\dimH Y$, we obtain \eqref{eq:set}.
\end{proof}

\begin{proof}[Proof of Theorem 1.3]
By Frostman's lemma, for any $k-1<s<\dimH X$ and $0<t<\dimH(Y\setminus H)$, there are $s$-Frostman measure $\mu$ and $t$-Frostman measure $\nu$ with $\supp(\mu)\subset X$ and $\supp(\nu)\subset Y\setminus H$. We need to verify the condition \eqref{eq:flat}. For any $k$-plane $H'\neq H$, $\mu(H')=\mu(H'\cap H)=0$ since $\dimH(H\cap H')\le k-1$. For $H'=H$, we have $\nu(H)=0$. So, Theorem \ref{thm:high} gives $(\mu,\nu)$ has $\sigma$-thin tubes for all $0\le\sigma<\min\{t,(s+t)/2,k\}$, which implies
\[
  \sup_{x\in X}\dimH\pi_x(Y\setminus\{x\})\ge\sup_{x\in X}\dimH\pi_x(Y\setminus H)\ge\sigma.
\]
Let $\sigma\nearrow\min\{t,(s+t)/2,k\}$, $s\nearrow\dimH X$ and $t\nearrow\dimH(Y\setminus H)$, we complete our proof.
\end{proof}

\section{Sharp examples}\label{sec:sharp}

We now determine the range for which the lower bound in Theorem \ref{thm:sets} is sharp. 
\begin{theorem}[Sharpness]\label{thm:sharp}
Let $1\leq k\le d-1$, $k-1<s\le d$ and $0\le t\le d$. There exist compact sets $X,Y\subset\R^d$ with $\dimH X=s$ and $\dimH Y=t$ such that , $\dimH(X\setminus H)=\dimH X$ for every affine $k$-plane $H\subset\R^d$ and
\[
\sup_{x\in X}\dimH\pi_x(Y\setminus\{x\})=\min\{t,\frac{s+t}{2},k\},
\]
if and only if
\begin{equation}\label{eq:sharp-range}
    t\le k\quad\text{or}\quad\max\{s,t\}\le k+1.
\end{equation}
Moreover, when $\max\{s,t\}\le k+1$, both $X$ and $Y$ can be chosen to lie in a common affine $(k+1)$-plane.
\end{theorem}

\begin{remark}
When $s>k-1$, $t>k$ and $\max\{s,t\}>k+1$, we can a obtain stronger lower bound. If $t>k+1$, by the trivial bound
\begin{equation}
\dimH\pi_x(Y\setminus\{x\})\ge \dimH Y-1 \quad\text{for all $x\in\R^d$},
\end{equation}
we have
\[
\sup_{x\in X}\dimH\pi_x(Y\setminus\{x\})\ge t-1>k=\min\{t,\frac{s+t}{2},k\}.
\]
If $k<t\le k+1$ and $s>k+1$, then $X$ is not contained in any $(k+1)$-plane. So we can apply Theorem \ref{thm:sets} for $k+1$ and obtain
\[
\sup_{x\in X}\dimH\pi_x(Y\setminus\{x\})\ge\min\{t,\frac{s+t}{2},k+1\}=t>k.
\]
This also explains the necessity of \eqref{eq:sharp-range}.
\end{remark}

\begin{remark}
Bright, Ren and Wang \cite[Section 5.4]{BRW} also construct sharp examples for radial projections by applying a projective transformation to sharp examples for orthogonal projections. In their construction, $X$ is contained in some affine $k$-plane $H$ and $Y\cap H=\varnothing$. Thus their examples also show that the lower bound in Theorem 1.3 is sharp.
\end{remark}

\subsection{Example in the plane}
The prototypical example comes from Mattila and Orponen \cite[Example 4.1]{MO}. We adapt their construction by using two coordinate grids and a grid of slopes. To place centres on two lines, we use a different projective chart on alternate levels of the same construction.

\begin{prop}
Let $0<s<t<2$ and $s+t<2$. There are compact sets $A\subset[0,1]$ and $Y\subset[0,1]\times[2,3]$ with $0<\HH^s(A)<\infty$ and $0<\HH^t(Y)<\infty$ such that the following holds. Take $X=A\times\{0,1\}$, then $\dimH(X\setminus\ell)=\dimH X$ for every line $\ell\subset\R^2$ and 
\begin{equation}\label{eq:two-rows}
  \dimH\left(\bigcup_{x\in X}\pi_x(Y)\right)\leq\frac{s+t}{2}.
\end{equation}
\end{prop}

\begin{proof}
Write $Q=[0,1]\times[2,3]$. For $j=0,1$, define two projective transformations by
\[
\Phi_j:\mathbb{RP}^2\longrightarrow\mathbb{RP}^2,\qquad[X:Y:Z]\mapsto[X:Z:Y-jZ].
\]
In Euclidean coordinates, each $\Phi_j$ takes the form
\begin{equation}
  (u,v)=\Phi_j(y)=\left(\frac{y_1}{y_2-j},\frac1{y_2-j}\right),\quad y=(y_1,y_2)\in Q.
\end{equation}
Both maps are bilipschitz on $Q$. Since for $x=(\xi,j)$, the direction
from $x$ to $y$ is determined by
\[
  \frac{y_1-\xi}{y_2-j }=u-\xi v,
\]
we have for each $j=0,1$
\begin{align*}
\dimH\left(\bigcup_{\xi\in A}\pi_{(\xi,j)}(Y)\right)=&\dimH\big\{\frac{y-(\xi,j)}{|y-(\xi,j)|}:\ y\in Y,\ \xi\in A\big\}\\
 =&\dimH\big\{\frac{y_1-\xi}{y_2-j}:\ (y_1,y_2)\in Y,\ \xi\in A \big\}\\
 =&\dimH\{u-\xi v:\ (u,v)\in\Phi_j(Y),\ \xi\in A\}.
\end{align*}
Thus, it suffices to bound the dimension of $S_j:=\{u-\xi v:\ (u,v)\in\Phi_j(Y),\ \xi\in A\}$.

Set
\[
r=\frac{s+t}{2t}\qquad \text{and}\qquad r'=\frac{1}{t}.
\]
Thus $1/2<r<1$ and $r<r'$. For an integer $n\geq2$ consider the grids
\begin{equation}\label{eq:QM}
  A_n=n^{-(2r-1)}\mathbb Z,\qquad
  B_{1,n}=n^{-r}\mathbb Z,\qquad
  B_{2,n}=n^{-(1-r)}\mathbb Z.  
\end{equation}
If $u=i/n^r\in B_{1,n}$, $v=m/n^{1-r}\in B_{2,n}$ and $\xi=l/n^{2r-1}\in A_n$, then
\[
  u-\xi v=\frac{i-lm}{n^r}.
\]
Intuitively speaking, within bounded subsets, all the values of $u-\xi v$ lie in a common set of $\sim n^r$ points, while $A_n$ has $\sim n^{2r-1}$ points and $B_{1,n}\times B_{2,n}$ has $\sim n$ points. At scale $n^{-r'}$, the three exponents are therefore 
\[
  \frac{r}{r'}=\frac{s+t}{2},\qquad\frac{2r-1}{r'}=s,\qquad \frac{1}{r'}=t.
\]

Now we construct $A$ and $Y$ by nested intervals and squares, starting with $[0,1]$ and $Q$. Let $\mathcal I_0=\{[0,1]\},\mathcal Q_0=\{Q\}$, and $R_{A,0}=R_{Y,0}=1$. Let $\mathcal{I}_{k-1}$ be the intervals obtained at the $(k-1)$-th level, and $\mathcal{Q}_{k-1}$ be the squares obtained at the $(k-1)$-th level. Let's show how to obtain the $k$-th level $\mathcal{I}_k$ and $\mathcal{Q}_k$. For an interval or square $P$, let $\frac{1}{2}P$ denote the interval or square that has the same center as $P$ and side length equal to half that of $P$. Let
\[
j_k=
\begin{cases}
0,&k\ \text{is odd},\\
1,&k\ \text{is even},
\end{cases}
\]
and $n=n_k$ be a sufficientlt large integer. For each $I\in\mathcal I_{k-1}$ of length $R_{A,k-1}$, let
\[
C(I):=A_n\cap\frac{1}{2}I=\big\{\frac{l}{n^{2r-1}}:\ l\in\mathbb Z,\ \frac{l}{n^{2r-1}}\in\frac{1}{2}I\big\}.
\]
Similarly, for each $P\in\mathcal Q_{k-1}$ of side length $R_{Y,k-1}$, let
\begin{align*}
C(P):=&\Phi_{j_k}^{-1}\left((B_{1,n}\times B_{2,n})\cap\Phi_{j_k}(\frac{1}{2}P)\right)\\
  =&\big\{z_{i,m}^{(k)}:\ i\in\mathbb Z,\ m\in\mathbb N,\ z_{i,m}^{(k)}\in\frac{1}{2}P\big\},
\end{align*}
where
\[
z_{i,m}^{(k)}:=\Phi_{j_k}^{-1}\left(\frac{i}{n^r},\frac{m}{n^{1-r}}\right)
=\left(\frac{i}{m n^{2r-1}},\,j_k+\frac{n^{1-r}}m\right).
\]
Since the $A_n$ is $n^{-(2r-1)}$-separated, we have
\[
|C(I)|\sim R_{A,k-1}n^{2r-1}.
\]
Moreover, since both $\Phi_0$ and $\Phi_1$ are bilipschitz on $Q$, the set $\Phi_{j_k}(\frac{1}{2}P)$ is comparable to a square of side length $\sim R_{Y,k-1}$. The horizontal and vertical spacings of the grid $B_{1,n}\times B_{2,n}$ are $n^{-r}$ and $n^{-(1-r)}$, respectively. Consequently, for sufficiently large $n$,
\[
|C(P)|\sim(R_{Y,k-1}n^r)(R_{Y,k-1}n^{1-r})=R_{Y,k-1}^2n.
\]
Fix a sufficiently small constant $c>0$ and let
\[
M_{A,k}=\lfloor cR_{A,k-1}n^{2r-1}\rfloor,\qquad M_{Y,k}=\lfloor cR_{Y,k-1}^2n\rfloor
\]
Select exactly $M_{A,k}$ points from $C(I)$ and $M_{Y,k}$ points from $C(P)$, and still denote the resulting sets of points as $C(I)$ and $C(P)$. To ensure that selectable points exist, we choose $n$ large enough such that $M_{A,k},M_{Y,k}\ge 2$. Define the side length at level $k$ by
\begin{equation}
R_{A,k}=R_{A,k-1}M_{A,k}^{-1/s},\qquad R_{Y,k}=R_{Y,k-1}M_{Y,k}^{-1/t},
\end{equation}
and define $\mathcal I_k$ and $\mathcal Q_k$ as follows
\begin{align*}
\mathcal I_k=&\big\{[\xi-\frac{R_{A,k}}{2},\xi+\frac{R_{A,k}}{2}]:\ \xi\in C(I)\ \text{for some $I\in\mathcal I_{k-1}$}\big\},\\
\mathcal Q_k=&\big\{z_{i,m}^{(k)}+[-\frac{R_{Y,k}}{2},\frac{R_{Y,k}}{2}]^2:\ z_{i,m}^{(k)}\in C(P)\ \text{for some $P\in\mathcal Q_{k-1}$}\big\}.
\end{align*}
Furthermore, we choose $n$ to be sufficiently large so that these intervals or squares are disjoint. Continuing this process, we obtain a nested sequence of closed intervals $\{\mathcal I_k\}_{k\in\mathbb N}$ and a nested sequence of closed squares $\{\mathcal Q_k\}_{k\in\mathbb N}$. Define
\[
A=\bigcap_{k=0}^\infty\bigcup_{I\in\mathcal I_k}I,\qquad Y=\bigcap_{k=0}^\infty\bigcup_{P\in\mathcal Q_k}P.
\]
The sets $A$ and $Y$ are nonempty and compact by construction. Write
\[
R_k=\max\{R_{A,k},R_{Y,k}\}\sim\max\{R_{A,k-1}^{1-1/s}n_k^{-r'},R_{Y,k-1}^{1-2/t}n_k^{-r'}\}.
\]
Let $n_k\gg n_{k-1}$ be chosen sufficiently large that $R_k\le n_k^{-r'+1/k}$.

Fix $j\in\{0,1\}$, and recall $S_j=\{u-\xi v:(u,v)\in\Phi_j(Y),\ \xi\in A\}$. Next we bound the dimension of $S_j$. Take a level $k$ with $j_k=j$, and write $n=n_k$. For every $\xi\in A$, suppose  $I\in\mathcal I_k$ containing $\xi$ is centred at some $l/n^{2r-1}\in A_n$. Likewise, for every $y\in Y$, suppose $P\in\mathcal Q_k$ containing $y$ is centred at some $z_{i,m}^{(k)}$. Since $\Phi_j$ is Lipschitz on $Q$, we have
\[
\xi=\frac{l}{n^{2r-1}}+O(R_{A,k}),\qquad
(u,v)=\Phi_j(y)
=\left(\frac{i}{n^r},\frac{m}{n^{1-r}}\right)+O(R_{Y,k}).
\]
Hence $|i-lm|\lesssim n^r$ and
\[
u-\xi v=\frac{i-lm}{n^r}+O(R_k).
\]
It follows that $S_j$ can be covered by a family $\mathcal J_k$ of $O(n_k^r)$ intervals of length $O(R_k)$. Therefore, for every $\sigma>(s+t)/2=r/r'$,
\[
\sum_{J\in\mathcal J_k}(\mathrm{diam}(J))^\sigma\lesssim_\sigma n_k^rR_k^\sigma
\le n_k^{\,r-r'\sigma+\sigma/k}\longrightarrow0,
\]
as $k\to\infty$ along the subsequence $j_k=j$. Thus $\HH^\sigma(S_j)=0$ for all $\sigma>(s+t)/2$. Hence,
\[
\dimH\left(\bigcup_{x\in X}\pi_x(Y)\right)=\max_{j=0,1}\dimH S_j\le\frac{s+t}{2}.
\]

\begin{remark}
For later use in the proof of sharpness for Corollary 1.7, we also record the following estimate. Fix $j\in\{0,1\}$ and consider the same sequence of scales $R_k$ with $j_k=j$. By construction,
\[
|A|_{R_k}\lesssim n_k^{2r-1},\qquad |S_j|_{R_k}\lesssim n_k^r.
\]
Consequently,
\[
|A\times S_j|_{R_k}\lesssim |A|_{R_k}|S_j|_{R_k}\lesssim n_k^{3r-1}.
\]
Since $(3r-1)/r'=(3s+t)/2$, the same argument as above gives
\begin{equation}\label{eq:two-rows-product}
\dimH(A\times S_j)\le\frac{3s+t}{2},\qquad j=0,1.
\end{equation}
\end{remark}

Next, we verify the sizes of $A$ and $Y$. By construction, let $\mu$ and $\nu$ be the natural probability measure on $A$ and $Y$. These are the unique Borel measures on $A$ and $Y$ which are uniformly distributed in the sense that for each $k$, any $I\in\mathcal I_k$ and any $P\in\mathcal Q_k$,
\[
\mu(I)=\frac{1}{|\mathcal I_k|}=R_{A,k}^s,\qquad \nu(P)=\frac{1}{|\mathcal Q_k|}=R_{Y,k}^t.
\]
In particular,
\[
\sum_{I\in\mathcal I_k}(\mathrm{diam}(I))^s=\mu(\bigcup_{I\in\mathcal I_k}I)=1,
\quad
\sum_{P\in\mathcal Q_k}(\mathrm{diam}(P))^t\sim_t \nu(\bigcup_{P\in\mathcal Q_k}P)=1.
\]
Letting $k\to\infty$ gives $\HH^s(A)<\infty$ and $\HH^t(Y)<\infty$. Moreover, through standard calculations, we can deduce that $\mu$ is a $s$-Frostman measure and $\nu$ is a $t$-Frostman measure. Then we get from the mass distribution principle that $\HH^s(A)>0$ and $\HH^t(Y)>0$.

Finally, for every line $\ell\subset\R^2$ with $X\cap\ell\neq\varnothing$, one of the two lines $\R\times\{0\}$ and $\R\times\{1\}$ intersects $\ell$ in at most one point. Since $s>0$,
it follows that $\dimH(X\setminus\ell)=\dimH A=s$.
\end{proof}

\subsection{Examples in higher dimensions}
\begin{proof}[Proof of Theorem~\ref{thm:sharp}]
The `` $\ge$ '' comes from Theorem \ref{thm:sets}. First suppose $(s+t)/2<\min\{t,k\}$. In this case, we can prove a stronger conclusion. Take $a=s-(k-1)$ and $b=t-(k-1)$, then $0<a<b<2$ and $a+b<2$. Take $X_0,Y_0$ from Proposition 4.4 with $\dimH X_0=a$ and $\dimH Y_0=b$. And define sets in $\R^{k+1}\subset\R^d$ by
\begin{equation}\label{eq:prod}
 X=X_0\times[0,1]^{k-1},\qquad Y=Y_0\times[0,1]^{k-1},
\end{equation}
Then $\dimH X=s$ and $\dimH Y=t$. Recall that $X_0=A\times\{0,1\}$. Thus $X$ is contained in the union of two parallel affine $k$-planes, each of which contains an $s$-dimensional subset of
$X$. For every affine $k$-plane $H\subset\R^d$ with $X\cap H\neq\varnothing$, one of these two $k$-planes intersects $H$ in a set of dimension at most $k-1$. Since $s>k-1$, it follows that
\[
\dimH(X\setminus H)=s=\dimH X.
\]

To estimate the dimension of radial projections, fix $(x_0,u)\in X$, for any $(y_0,v)\in Y$,
\[
\pi_{(x_0,u)}\big((y_0,v)\big)=\frac{(\pi_{x_0}(y_0),w)}{\sqrt{1+|w|^2}},
\]
where,
\[
w=\frac{v-u}{|y_0-x_0|}.
\]
Since $\dist(X_0,Y_0)\ge 1$, we have 
\begin{align*}
\dimH\left(\bigcup_{x\in X}\pi_x(Y)\right)\le&\dimH\big\{\frac{(\theta,w)}{\sqrt{1+|w|^2}}:\ \theta\in\bigcup_{x_0\in X_0}\pi_{x_0}(Y_0),\ w\in[-1,1]^{k-1}\big\}\\
  \le&\dimH\left(\bigcup_{x_0\in X_0}\pi_{x_0}(Y_0)\right)+k-1\\
  \le&\frac{a+b}{2}+k-1\\
  =&\frac{s+t}{2}.
\end{align*}

It remains to consider the case $(s+t)/2\ge\min\{t,k\}$. Take two disjoint compact sets $X,Y\subset\R^d$ of dimensions $s,t$, respectively, such that $X$ is $s$-Ahlfors regular and is not contained in any affine $k$-plane. When $\max\{s,t\}\le k+1$, we choose both sets in a common affine $(k+1)$-plane. For every affine $k$-plane $H\subset\R^d$, since $X\not\subset H$, there are $x\in X\setminus H$ and $r>0$ such that $H\cap B(x,r)=\varnothing$. By Ahlfors regularity,
\[
\HH^s(X\setminus H)\ge\HH^s(X\cap B(x,r))\gtrsim r^s>0.
\]
Therefore $\dimH(X\setminus H)=s=\dimH X$, as desired.

If $t\le k$, since $\pi_x$ is locally Lipschitz,
we immediately obtain
\[
\dimH\pi_x(Y)\le\dimH Y=t,\quad\text{for all $x\in X$.}
\]
If $t>k$, then $\max\{s,t\}\le k+1$ by \eqref{eq:sharp-range}. Since $X$ and $Y$ are contained in a common affine $(k+1)$-plane, we have trivially
\[
\dimH\pi_x(Y)\le\dimH\mathbb S^k=k,\quad\text{for all $x\in X$.}\qedhere
\]
\end{proof}

\section{Proofs of three applications}

We first prove the trichotomy for the exceptional set of radial projections.
\begin{proof}[Proof of Corollary 1.5]
Set $s=\dimH E_\sigma(Y)$ and $t=\dimH Y$. Suppose first that $E_\sigma(Y)$ is not contained in any affine $k$-plane. Assume to the contrary that $s>\max\{k-1,2\sigma-t\}$. Then $s>k-1$ and $s>2\sigma-t$. Thus $\min\{t,(s+t)/2,k\}>\sigma$. Applying Theorem \ref{thm:sets} to $X=E_\sigma$ and $Y$, there exists $x\in E_\sigma(Y)$ such that $\dimH\pi_x(Y\setminus\{x\})>\sigma$, a contradiction.

Next we assume $E_\sigma(Y)$ is a proper subset of an affine $k$-plane $H$. Set $t'=\dimH(Y\setminus H)$. Then there exists a point $x\in H$ such that
\begin{align*}
\sigma<&\dimH\pi_x(Y\setminus\{x\})\\
  \le&\max\{\dimH\pi_x((Y\cap H)\setminus\{x\}),\dimH\pi_x(Y\setminus H)\}\\
  \le&\max\{k-1,t'\}.
\end{align*}
By the definition of $k$, we get $\sigma<t'$. Assume to the contrary that $s>\max\{k-1,2\sigma-t'\}$. Then $s>k-1$ and $s>2\sigma-t'$. Thus $\min\{t',(s+t')/2,k\}>\sigma$. Applying Theorem 1.3 to $X=E_\sigma(Y)$ and $Y$, there exists $x\in E_\sigma(Y)$ such that $\dimH\pi_x(Y\setminus\{x\})>\sigma$, a contradiction.

Finally, assume $E_\sigma(Y)=H$ for some affine $k$-plane $H$. Set $t'=\dimH(Y\setminus H)$. If $t'>\sigma$, Theorem 1.3 gives
\[
\sup_{x\in H}\dimH\pi_x(Y\setminus\{x\})\ge\min\{t',\frac{k+t'}{2},k\}>\sigma.
\]
But for any $x\in H=E_\sigma(Y)$, we have $\dimH\pi_x(Y\setminus\{x\})\le\sigma$, a contradiction. Conversely, assume $t'=\dimH(Y\setminus H)\le\sigma$ for some affine $k$-plane $H$, then $\dimH(Y\cap H)=t$ since $\sigma<t$. For any $x\in H$,
\[
\dimH\pi_x(Y\setminus\{x\})\le\max\{k-1,t'\}\le\sigma.
\]
It follows that $H\subset E_\sigma(Y)$. On the other hand, for $x\notin H$, since $\pi_x|_H$ is a locally bilipschitz map,
\[
\dimH\pi_x(Y\setminus\{x\})\ge\dimH\pi_x(Y\cap H)=\dimH(Y\cap H)=t>\sigma.
\]
Therefore $E_\sigma(Y)\subset H$.
\end{proof}

As we mentioned at the beginning, Theorem 1.1 and 1.3 together are equivalent to Corollary 1.5. Next, we provide the proof for the reverse direction.

\begin{proof}[Proof that Corollary 1.5 implies Theorems 1.1 and 1.3.]
Write $ \dimH X=s>k-1$ and $\dimH Y=t$. Suppose first that $X$ is not contained in any affine $k$-plane and that
\[
\sup_{x\in X}\dimH\pi_x(Y\setminus\{x\})<\sigma<\min\left\{t,\frac{s+t}{2},k\right\}.
\]
Then $X\subset E_\sigma(Y)$. Let $j$ be the unique integer satisfying $j-1\le\sigma<j$. Since $j\le k$, the exceptional set $E_\sigma(Y)$ is not contained in any affine $j$-plane. By Corollary 1.5 (i),
\[
s=\dimH X\le\dimH E_\sigma(Y)\le\max\{j-1,2\sigma-t\}<s,
\]
a contradiction.

Suppose next that $X\subset H$ for some affine $k$-plane $H$, and write $t'=\dimH(Y\setminus H)$. Assume to the contrary that
\[
\sup_{x\in X}\dimH\pi_x(Y\setminus\{x\})<\sigma<\min\left\{t',\frac{s+t'}2,k\right\}.
\]
Define $j$ as above. If $E_\sigma(Y)$ is not contained in any affine $j$-plane, the similar argument gives a contradiction. Otherwise, $E_\sigma(Y)$ is contained in some affine $j$-plane. Since $X\subset E_\sigma(Y)$ and $s>k-1$, we necessarily have $j=k$ and $E_\sigma(Y)\subset H$. Since $t'>\sigma$, Corollary 1.5 (iii) rules out the case that $E_\sigma(Y)=H$. Thus, by Corollary 1.5 (ii),
\[
s\le\dimH E_\sigma(Y)\le\max\{k-1,2\sigma-t'\}<s.
\]
This completes the proof.
\end{proof}

Then we prove the sum-product type estimate.
\begin{proof}[Proof of Corollary 1.6]
We will apply Theorem \ref{thm:sets} to the sets $X=A_1\times\cdots\times A_d$ and $Y=B_1\times\cdots\times B_d$. Since each $A_i$ contains at least two points, $X$ is not contained in any $k$-plane. Then for every $\varepsilon>0$ there exists a point $x=(a_1,...,a_d)\in X$ such that
\[
\dimH\pi_x(Y\setminus\{x\})\ge\min\{\dimH Y,\frac{\dimH X+\dimH Y}{2},k\}-\varepsilon\ge\min\{\beta,\frac{\alpha+\beta}{2},k\}-\varepsilon.
\]
Now, it suffices to prove
\[
\dimH\mathcal S\ge\dimH\pi_x(Y\setminus\{x\}),\quad\text{for any $x\in X$}.
\]

Fix $x=(a_1,...,a_d)\in X$. Notice that the projective transformation
\[
\Phi(v)=\left(\frac{v_2}{v_1},...,\frac{v_d}{v_1}\right),\quad v=(v_1,...,v_d)\in\mathbb S^{d-1}\cap\{v_1\neq0\}
\]
is locally bilipschitz, it follows that
\begin{align*}
\dimH\mathcal S\ge&\dimH\left\{\left(\frac{a_2-b_2}{a_1-b_1},...,\frac{a_d-b_d}{a_1-b_1}\right):\ b_i\in B_i,a_1\neq b_1\right\}\\
 =&\dimH\{\pi_x(y):\ y=(b_1,...,b_d)\in Y,\ b_1\neq a_1\}.
\end{align*}
For the remaining part, write $a'=(a_2,...,a_d)$ and $Y'=B_2\times\cdots\times B_d$, and we have
\begin{align*}
\dimH\{\pi_x(y):\ y=(a_1,b')\in Y,\ b'\neq a'\}=&\dimH\left\{\left(0,\frac{b'-a'}{|b'-a'|}\right):\ b'\in Y',\ b'\neq a'\right\}\\
  =&\dimH\pi_{a'}(Y'\setminus\{a'\})\\
  \le&\dimH Y'\\
  =&\dimH(a'-Y').
\end{align*}
Note that this part only needs to be considered when $a_1 \in B_1$. Since $A_1$ contains at least two points, there is $a_1^*\in A_1$ with $a_1^*\neq a_1$. It follows that
\begin{align*}
\dimH(a'-Y')=&\dimH\left(\frac{a'-Y'}{a_1^*-a_1}\right)\\
  =&\dimH\left\{\left(\frac{a_2-b_2}{a_1^*-a_1},...,\frac{a_d-b_d}{a_1^*-a_1}\right):\ b_i\in B_i\right\}\\
  \le&\dimH\mathcal S,
\end{align*}
as desired.
\end{proof}

Finally, we prove the generalization of the continuum version of Beck's theorem.
\begin{proof}[Proof of Corollary 1.7]
Let $0\le\sigma<\min\{\dimH Y,(\dimH X+\dimH Y)/2,k\}$ and
\[
B:=\{x\in X:\ \dimH\pi_x(Y\setminus\{x\})\le\sigma\}.
\]
Take
\[
\varepsilon=\min\{\dimH Y,\frac{\dimH X+\dimH Y}{2},k\}-\sigma>0.
\]
Let $E_\varepsilon$ be the exceptional set defined in Corollary 1.2. Then $B=E_\varepsilon$. Therefore, Corollary 1.2 shows that $\dimH(X\setminus B)=\dimH X$.

Then, by definition, for each $x\in X\setminus B$ there exists a family $\mathcal L_x\subset\mathcal L(X,Y)$ of lines containing $x$ with $\dimH\mathcal L_x\ge\sigma$. Therefore, the line set
\[
\mathcal L(X,Y)\supset\bigcup_{x\in X\setminus B}\mathcal L_x
\]
contains a (dual) $(\sigma,\dimH X)$-Furstenberg set, and thus $\dimH\mathcal L(X,Y)\ge\sigma+\min\{\sigma,\dimH X\}$ by \cite[Theorem 4]{BFR}. Let $\sigma\nearrow\min\{\dimH Y,(\dimH X+\dimH Y)/2,k\}$, we obtain
\begin{align*}
\dimH\mathcal L(X,Y)\ge&\min\{2\dimH Y,\dimH X+\dimH Y,2k,\frac{3\dimH X+\dimH Y}{2},\dimH X+k\}\\
  =&\min\{2\dimH Y,\frac{3\dimH X+\dimH Y}{2},\dimH X+k,2k\}.
\end{align*}
Here we only need to notice that
\[
\dimH X+\dimH Y\ge\min\{2\dimH Y,\frac{3\dimH X+\dimH Y}{2}\}.
\]
This proves \eqref{eq:beck-one}.

Now suppose that $\dimH Y>k-1$. If $\dimH X\le\dimH Y$, then $m=\dimH X$, $M=\dimH Y$ and \eqref{eq:beck-two} follows immediately from \eqref{eq:beck-one}, since $2M\ge(3m+M)/2$.

Suppose that $\dimH X>\dimH Y$, then $m=\dimH Y$ and $M=\dimH X$. Fix $k-1\le\sigma<\min\{(M+m)/2,k\}\le\min\{M,d-1\}$ and recall the exceptional set
\[
E_\sigma(X)=
\{y\in\R^d:\ \dimH\pi_y(X\setminus\{y\})\le\sigma\}
\]
defined in Corollary 1.5. Since $\dimH(X\setminus H)=\dimH X=M>\sigma$ for every affine $k$-plane $H$, case (iii) of Corollary 1.5 cannot occur. Moreover, in either case (i) or
case (ii), we have
\[
\dimH E_\sigma(X)\le\max\{k-1,2\sigma-M\}<m.
\]
Consequently, $\dimH(Y\setminus E_\sigma(X))=m$, and then $\mathcal L(X,Y)$ contains a (dual) $(\sigma,m)$-Furstenberg set. Applying \cite[Theorem 4]{BFR} as above, we obtain
\[
\dimH\mathcal L(X,Y)\ge\sigma+\min\{\sigma,m\}.
\]
Let $\sigma\nearrow\min\{(M+m)/2,k\}$, we obtain
\begin{align*}
\dimH\mathcal L(X,Y)
&\ge\min\{M+m,2k,\frac{M+3m}{2},m+k\}\\
&=\min\{\frac{3m+M}{2},m+k,2k\}.
\end{align*}
This proves \eqref{eq:beck-two}.

Now, we prove the sharpness of \eqref{eq:beck-two}. For the necessity of the condition
$M\le k+1$, relabel the sets $X,Y$ as $X',Y'$ such that $\dimH X'=m$ and $\dimH Y'=M$. Assume that $M>k+1$. By the trivial estimate
\[
\dimH\pi_x(Y'\setminus\{x\})\ge M-1,\quad\text{for all $x\in X'$,}
\]
$\mathcal L(X,Y)$ contains a (dual) $(M-1,m)$-Furstenberg set. By \cite[Theorem 4]{BFR} again,
\begin{align*}
\dimH\mathcal L(X,Y)
&\ge M-1+\min\{M-1,m\}\\
&>k+\min\{k,m\}\\
&\ge\min\{\frac{3m+M}{2},m+k,2k\}.
\end{align*}
Thus the lower bound in \eqref{eq:beck-two}
is not sharp when $M>k+1$.

Suppose that $M\le k+1$. We first consider the case $m<M$ and $m+M<2k$. Set $a=m-(k-1)$ and $b=M-(k-1)$, then $0<a<b<2$ and $a+b<2$. Take the compact sets $A,Y_0$ constructed in Proposition 4.4 with $\dimH A=a$ and $\dimH Y_0=b$. As in the proof of Theorem \ref{thm:sharp}, define
\[
X'=A\times\{0,1\}\times[0,1]^{k-1},\qquad Y'=Y_0\times[0,1]^{k-1}
\]
in $\R^{k+1}\subset\R^d$. Then $\dimH X'=m$ and $\dimH Y'=M$. Recall that for every affine $k$-plane $H\subset\R^d$, we have $\dimH(X'\setminus H)=m$. We claim that $\dimH(Y'\setminus H)=M$ as well.
Indeed, take $x\in X'\setminus H$. Since the restriction of $\pi_x$ to $H$ is locally
bilipschitz, we have
\begin{align*}
\dimH(Y'\cap H)
&=\dimH\pi_x(Y'\cap H)\\
&\le\dimH\pi_x(Y')\\
&\le\frac{m+M}{2}<M,
\end{align*}
where we used the construction in the proof of Theorem \ref{thm:sharp}. This proves the claim. Therefore, either $X'$ or $Y'$ can be chosen as the required $X$.

It remains to estimate the dimension of $\mathcal L(X',Y')$. Recall that for $j=0,1$,
\[
S_j=
\left\{\frac{y_1-\xi}{y_2-j}:\ (y_1,y_2)\in Y_0,\ \xi\in A\right\}.
\]
By \eqref{eq:two-rows-product},
\begin{equation}\label{eq:beck-product}
\dimH(A\times S_j)\le\frac{3a+b}{2}.
\end{equation}
Fix $j\in\{0,1\}$. For any $x=(\xi,j,u)\in X'$ and $y=(y_1,y_2,v)\in Y'$, the line connecting $x$ and $y$ can be written as
\[
(\xi,j,u)+\R(z,1,w),
\]
where
\[
z=\frac{y_1-\xi}{y_2-j}\in S_j,\qquad w=\frac{v-u}{y_2-j}\in[-1,1]^{k-1}.
\]
Hence, we consider the map
\[
F_j(\xi,z,u,w)=(\xi,j,u)+\R(z,1,w).
\]
Since $F_j$ is locally Lipschitz, we have
\begin{align*}
\dimH\mathcal L(A\times\{j\}\times[0,1]^{k-1},\ Y')&\le\dimH\left(F_j(A\times S_j\times[0,1]^{k-1}\times[-1,1]^{k-1})\right)\\
&\le\dimH\left(A\times S_j\times[0,1]^{k-1}\times[-1,1]^{k-1}\right)\\
&\le\dimH(A\times S_j)+2(k-1)\\
&\le\frac{3a+b}{2}+2(k-1)\\
&=\frac{3m+M}{2}.
\end{align*}
Taking the union over $j=0,1$, we obtain
\[
\dimH\mathcal L(X',Y')
\le\frac{3m+M}{2}.
\]
This proves the sharpness of \eqref{eq:beck-two}
in this case.

Finally, suppose that $m=M$ or $m+M\ge 2k$. Take two disjoint compact Ahlfors regular sets $X,Y$ contained in a common affine $(k+1)$-plane. As in the proof of Theorem \ref{thm:sharp}, $X$ and $Y$ can be chosen such that $\dimH(X\setminus H)=\dimH X$ and $\dimH(Y\setminus H)=\dimH Y$ for every affine $k$-plane $H\subset\R^d$. Relabel the sets as $X',Y'$ so that $\dimH X'=m$ and $\dimH Y'=M$.

Since $X'$ and $Y'$ are separated and Ahlfors regular, we have
\[
\dimH\mathcal L(X',Y')
\le\dimH(X'\times Y')=m+M.
\]
On the other hand, recall $X'$ and $Y'$ are contained in a common affine $(k+1)$-plane, every line in $\mathcal L(X',Y')$ passes through a point of $X'$ and has a direction in
$\mathbb S^k$. Thus
\[
\dimH\mathcal L(X',Y')\le\dimH(X'\times\mathbb S^k)=m+k.
\]
Moreover, we have the trivial upper bound
\[
\dimH\mathcal L(X',Y')\le\dimH\mathcal A(k+1,1)=2k.
\]
Consequently,
\[
\dimH\mathcal L(X,Y)\le\min\{m+M,m+k,2k\}=\min\{\frac{3m+M}{2},m+k,2k\},
\]
where the last equality follows from the assumption that $m=M$ or $m+M\ge2k$. This completes the proof.
\end{proof}

\end{document}